\RequirePackage{amsthm}
\documentclass[pdflatex,sn-mathphys-num]{sn-jnl}
\usepackage{graphicx,url}
\usepackage{amsmath,amssymb,amsthm}
\usepackage{xcolor}
\usepackage{enumitem}

\theoremstyle{thmstyleone}
\newtheorem{theorem}{Theorem}[section]
\newtheorem{lemma}[theorem]{Lemma}
\newtheorem{proposition}[theorem]{Proposition}
\theoremstyle{thmstylethree}
\newtheorem{definition}[theorem]{Definition}
\newtheorem{remark}[theorem]{Remark}
\newtheorem{example}[theorem]{Example}

\begin{document}

\title[Lebesgue integral shape descriptors: Lipschitz stability and Poincar\'e inequalities]{Lebesgue Integral Shape Descriptors: Lipschitz Stability and Poincar\'e Inequalities with Applications to UAV Localization}

\author[1,2,3,4]{\fnm{Pham Thanh} \sur{Huu}}
\author[1,2,3]{\fnm{Phan Thanh} \sur{An}}
\author*[1,2,3]{\fnm{Anh-D\~ung} \sur{Tran}}\email{tadung.sdh231@hcmut.edu.vn}
\author[3]{\fnm{Duong Xuan} \sur{Vinh}}
\author[1,2,3]{\fnm{Quan Van} \sur{On}}

\affil[1]{\orgdiv{Institute of Mathematical and Computational Sciences and Faculty of Applied Science}, \orgname{Ho Chi Minh City University of Technology}, \orgaddress{\street{268 Ly Thuong Kiet, Dien Hong Ward}, \city{Ho Chi Minh City}, \country{Vietnam}}}
\affil[2]{\orgdiv{Department of Applied Mathematics, Faculty of Applied Science}, \orgname{Ho Chi Minh City University of Technology}, \orgaddress{\street{268 Ly Thuong Kiet, Dien Hong Ward}, \city{Ho Chi Minh City}, \country{Vietnam}}}
\affil[3]{\orgname{Vietnam National University Ho Chi Minh City}, \orgaddress{\street{Linh Xuan Ward}, \city{Ho Chi Minh City}, \country{Vietnam}}}
\affil[4]{\orgname{VNX Robotics Co.}, \orgaddress{\street{180--182 Ly Chinh Thang Street, Nhieu Loc Ward}, \city{Ho Chi Minh City}, \country{Vietnam}}}

\abstract{Let $\Omega$ and $\mathcal{O}$ be bounded subsets of $\mathbb{R}^d$. A descriptor $W(x^*)$ at a point $x^*\in\Omega\setminus \mathcal{O}$ is defined by the Lebesgue integral of a weight function over the region visible from $x^*$ restricted to a fixed partition of a neighborhood of $x^*$. In this paper, for each such vertex $x^*$, we state and prove three important results related to the descriptor \(W(x^*)\) defined via the Lebesgue integral over visibility regions in a bounded environment: (i) local Lipschitz continuity, (ii) an oscillation estimate, and (iii) a Poincar\'e-Wirtinger inequality. These results are analogs of differentiation under the integral sign and the Poincar\'e inequality. Finally, we discuss applications of these theoretical results to unmanned aerial vehicle (UAV) localization in Global Positioning System (GPS)-denied environments with obstacles.}

\keywords{Lebesgue integral, visibility, Lipschitz continuity, Poincar\'e--Wirtinger inequality, shape descriptor, UAV localization}

\pacs[MSC Classification]{28A25, 26B35, 46E35, 28A75, 65D30, 68T45}

\maketitle

\section{Introduction}
 Localization of UAV navigation systems in unknown or partially known environments remains a fundamental challenge in robotics, autonomous navigation, and spatial reasoning, particularly when global positioning systems (GPS) are unavailable or unreliable.
To address this challenge, traditional approaches often rely on geometric features such as corners, edges, or polygonal representations extracted from sensor data (e.g., LiDAR, radar, or depth cameras) \cite{thrun2005probabilistic,OUYANG20241,phan2025sequences,an2026pointfeature}.
In many localization systems, the UAV first extracts a compact geometric descriptor from its local observation and subsequently compares this descriptor with a precomputed map or a database of reference descriptors. Therefore, the quality of the descriptor plays a crucial role in localization accuracy, robustness, and computational efficiency.  In An et al. \cite{an2026}, 
we already propose a novel shape descriptor $W(x^*)$  at a vertex $x^*$ of a polygon based on Lebesgue integration.
While several recent studies have utilized area-based features for UAV localization (e.g., Ouyang et al. \cite{OUYANG20241}), our approach mathematically formalizes area computation through Lebesgue integration. This framework offers significant flexibility, allowing us to readily modify the integrand to suit specific localization requirements.

In this paper, we consider  local Lipschitz continuity,  oscillation estimate, and  Poincar\'e-Wirtinger inequality of Lebesgue integration. These results are analogues of differentiation under the integral sign and the Poincar\'e inequality. As a cornerstone of functional analysis, the Poincaré inequality finds profound applications in the study of partial differential equations. By Rademacher's theorem, local Lipschitz continuity guarantees weak differentiability almost everywhere, classifying the descriptor field within the Sobolev space $W^{1,p}$. This level of regularity enables the application of the Poincaré-Wirtinger inequality, effectively bounding the $L^p$ oscillation of $W(x^*)$ strictly in terms of its gradient norm.
To illustrate its practical utility, we examine the planar case \(d = 2\) with a polar partition of the neighborhood \(U = B(0,R)\) into \(N_r\) concentric rings and \(N_\theta\) angular sectors. A UAV is in $\mathbb{R}^3$ and $x^*$ is in the plane that depends on the UAV (for example, $x^*$ is a vertex of the contour forming the building on the plane that contains the point obtained by orthogonally projecting the UAV onto the plane).  To determine the UAV's location, we determine the location of $x^*$.

Since practical computation of $W(x^*)$ from sensor or imagery data requires discretizing the neighborhood $U(x^*)$ into finitely many cells (e.g., pixels or grid elements), we further establish a consistency theorem guaranteeing that the resulting discrete descriptor $W^h(x^*)$ converges to the exact descriptor $W(x^*)$ as the mesh size $h$ tends to zero, with a linear rate under a Lipschitz condition on $f$ and a finite Minkowski content condition on $\partial V(x^*)$.

The paper is organized as follows. Section \ref{ShapeDescriptor}  recalls  the shape vector defined by the Lebesgue integral over a visibility-constrained region in a $d$-dimensional environment.  In Section \ref{BoundedDirectional},  local Lipschitz continuity,  oscillation estimate, and  Poincar\'e-Wirtinger inequality are shown.  These also indicate that they are useful for calculating the Lebesgue-integral-based descriptor  during map matching.
Section \ref{Sampling Refinement} indicates that the resulting discrete descriptor $W^h(x^*)$ converges to the exact descriptor $W(x^*)$ as the mesh size $h$ tends to zero. Section \ref{Application4UAV} applies the theoretical results to the problem of UAV localization in GPS-denied environments with obstacles.

\section{Shape Descriptor based on Lebesgue Integration over Visibility-Constrained Regions}
\label{ShapeDescriptor}
Let \(\Omega \subset \mathbb{R}^d\) be a bounded set, \(\mathcal{O} \subset \Omega\) be the obstacle set, and \(x^* \in \Omega \setminus \mathcal{O}\). Consider a fixed partition \(\{U_i\}_{i=1}^N\) of a neighborhood \(U\) of the origin. Define:

\begin{equation}
U_i(x^*) := x^* + U_i, \quad i = 1, \dots, N. 
\end{equation}

The visibility set from \(x^*\) is defined as:

\begin{equation}\label{eq: visibility-set}
V(x^*) := \operatorname{int}\left(\{x \in \Omega \mid \lambda x^* + (1-\lambda)x \notin \mathcal{O}, \quad \forall \lambda \in (0,1)\}\right). 
\end{equation}

Let \(f: \mathbb{R}^d \to \mathbb{R}\) be a measurable function with
 $f\in L^{1}(\Omega-\Omega)$, where \[
\Omega-\Omega
=
\{x-y:\;x,y\in\Omega\}.
\]

The descriptor \(W(x^*) \in \mathbb{R}^N\) has components:

\begin{equation}\label{eq: descriptor-components}
w_i(x^*) := \int_{\mathbb{R}^d} f(x - x^*) \, \chi_{V(x^*) \cap U_i(x^*) \cap \Omega}(x) \, dm(x), \quad i = 1, \dots, N, 
\end{equation}

where \(m\) denotes the Lebesgue measure in \(\mathbb{R}^d\).

We now recall Lebesgue spaces. Let \(E\subseteq\mathbb{R}^d\) be a Lebesgue-measurable set. For \(1\leq p<\infty\), the Lebesgue space \(L^p(E)\) consists of equivalence classes, modulo equality almost everywhere, of measurable functions \(g:E\to\mathbb{R}\) satisfying
\[
\int_E |g(x)|^p\,dm(x)<\infty.
\]
The corresponding norm is
\[
\|g\|_{L^p(E)}
=\left(\int_E |g(x)|^p\,dm(x)\right)^{1/p}.
\]
The space \(L^\infty(E)\) consists of equivalence classes of essentially bounded measurable functions, equipped with the norm
\[
\|g\|_{L^\infty(E)}
=\operatorname*{ess\,sup}_{x\in E}|g(x)|.
\]
Here, the essential supremum is the smallest nonnegative bound for \(|g|\) that holds almost everywhere on \(E\).

The spaces \(L^p(E)\), \(1\leq p\leq\infty\), are Banach spaces under their respective norms. In particular, \(L^1(E)\) consists of absolutely integrable functions, while \(L^\infty(E)\) consists of essentially bounded functions. The norms satisfy the triangle inequality, and, for conjugate exponents \(p,q\in[1,\infty]\) with \(1/p+1/q=1\), Hölder's inequality gives
\[
\int_E |fg|\,dm
\leq \|f\|_{L^p(E)}\|g\|_{L^q(E)}
\]
whenever \(f\in L^p(E)\) and \(g\in L^q(E)\). These are standard properties of Lebesgue spaces; see Folland \cite{Folland}.

\begin{remark}
Since \(\Omega\) is bounded and \(f \in L^{1}(\Omega-\Omega)\), for every \(x^* \in \Omega \setminus \mathcal{O}\),
\[
\int_{\Omega} |f(x - x^*)| \, dm(x) < \infty.
\]
Hence, the integral defining \(w_i(x^*)\) is well-defined. If one assumes the stronger condition \(f \in L^\infty(\mathbb{R}^d)\), then the simpler estimate
\[
\int_{\Omega} |f(x - x^*)| \, dm(x) \le \|f\|_{L^\infty(\mathbb{R}^d)} m(\Omega) < \infty
\]
also holds. However, only the local integrability assumption \(f \in L^{1}(\Omega-\Omega)\) is necessary for well-definedness of the integrals.
\end{remark}

\section{Bounded Directional Derivative and Oscillation Estimate and Poincar\'e-Wirtinger Inequality for the Descriptor}
\label{BoundedDirectional}

The analogue of differentiation under the integral sign is now addressed. Recall that, for any two sets $A,B\subseteq\mathbb{R}^d$, the symmetric difference of  $A$ and $B$ is defined by
$A\triangle B=(A\setminus B)\cup(B\setminus A)$. Thus,  $A\triangle B$ consists of the points belonging to exactly one of the two sets. We denote by $m(A\triangle B)$ the Lebesgue measure of their symmetric difference; in particular, when $d=2$, it represents the area of the region where $A$ and  $B$  differ.

\begin{theorem}[Local Lipschitz Property of \(W\)]
\label{thm:lipschitz}
Assume the following conditions hold:

\begin{enumerate}[label=(\roman*)]
    \item \(f\) is Lipschitz on \(\mathbb{R}^d\) with constant \(\mathrm{Lip}(f) < \infty\) and \(f \in L^\infty(\mathbb{R}^d)\).
    \item The set-valued map \(E_i(x^*) := V(x^*) \cap U_i(x^*)\) is locally Lipschitz in the symmetric difference measure: for each \(x^* \in \Omega \setminus \mathcal{O}\), there exists a neighborhood \(\mathcal{V}(x^*)\) and a constant \(M_{x^*} > 0\) such that:
    \begin{equation}
    m(E_i(y) \triangle E_i(z)) \le M_{x^*} \|y - z\|, \quad \forall y, z \in \mathcal{V}(x^*), \quad i = 1, \dots, N. 
    \end{equation}
\end{enumerate}
 Then, for every \(y, z \in \mathcal{V}(x^*)\), we have:
 \begin{equation}
\| W(y) - W(z) \| \le \sqrt{N} \left( \mathrm{Lip}(f) m(\Omega) + \|f\|_{L^\infty(\mathbb{R}^d)} M_{x^*} \right) \|y - z\|. 
\end{equation}
In particular, \(W\) is locally Lipschitz on \(\Omega \setminus \mathcal{O}\). By Rademacher's theorem, \(W\) is differentiable almost everywhere and \(\nabla W\) is bounded by the same Lipschitz constant.
\end{theorem}

\begin{proof}
Since  $\Omega$ is bounded,  \(m(E_i(y)) \le K:=m(\Omega)<+\infty\), for each \(i = 1, \dots, N\). Take an arbitrary \(y, z \in \mathcal{V}(x^*)\). Consider:

\begin{equation}
\begin{aligned}
|w_i(y) - w_i(z)|
&= \left| \int_{\Omega} f(x-y)\chi_{E_i(y)} \, dm - \int_{\Omega} f(x-z)\chi_{E_i(z)} \, dm \right| \\
&\le \underbrace{\left| \int_{\Omega} (f(x-y) - f(x-z))\chi_{E_i(y)} \, dm \right|}_{I_1} \\
&\quad + \underbrace{\left| \int_{\Omega} f(x-z)(\chi_{E_i(y)} - \chi_{E_i(z)}) \, dm \right|}_{I_2}.
\end{aligned} 
\end{equation}

\textbf{Estimate of \(I_1\):} Since \(f\) is Lipschitz on \(\mathbb{R}^d\), we have:
\begin{equation}
|f(x-y) - f(x-z)| \le \mathrm{Lip}(f) \|y - z\|. 
\end{equation}

Therefore:
\begin{equation}
I_1 \le \mathrm{Lip}(f) \|y - z\| \int_{\Omega} \chi_{E_i(y)} \, dm = \mathrm{Lip}(f) \|y - z\| \, m(E_i(y)) \le \mathrm{Lip}(f) K \|y - z\|. 
\end{equation}

\textbf{Estimate of \(I_2\):} Observe that:
\begin{equation}
|\chi_{E_i(y)} - \chi_{E_i(z)}| = \chi_{E_i(y) \triangle E_i(z)}. 
\end{equation}

Since \(f \in L^\infty(\mathbb{R}^d)\), we get:
\begin{equation}
\begin{aligned}
I_2 &\le \|f\|_{L^\infty(\mathbb{R}^d)} \int_{\Omega} |\chi_{E_i(y)} - \chi_{E_i(z)}| \, dm \\
&= \|f\|_{L^\infty(\mathbb{R}^d)} \, m(E_i(y) \triangle E_i(z)) \\
&\le \|f\|_{L^\infty(\mathbb{R}^d)} M_{x^*} \|y - z\|.
\end{aligned} 
\end{equation}

Combining (8) and (10), we obtain for each component:
\begin{equation}
|w_i(y) - w_i(z)| \le \left( \mathrm{Lip}(f) K + \|f\|_{L^\infty(\mathbb{R}^d)} M_{x^*} \right) \|y - z\|. 
\end{equation}

Taking the Euclidean norm over all \(N\) components, we have:
\begin{equation}
\| W(y) - W(z) \| \le \sqrt{N} \left( \mathrm{Lip}(f) K + \|f\|_{L^\infty(\mathbb{R}^d)} M_{x^*} \right) \|y - z\|. 
\end{equation}

Thus, \(W\) is Lipschitz on the neighborhood \(\mathcal{V}(x^*)\). Since \(x^*\) was arbitrary, \(W\) is locally Lipschitz on \(\Omega \setminus \mathcal{O}\). By Rademacher's theorem, \(W\) is differentiable almost everywhere and its gradient is bounded by the Lipschitz constant.
\end{proof}

\begin{remark}
Unlike the classical theorem of differentiation under the integral sign, we cannot move the derivative inside the integral because the function \(\chi_{V(x^*)}\) is not differentiable with respect to \(x^*\) (it is discontinuous at the boundary of the visibility region). Instead, we prove the local Lipschitz property, which is a weaker but sufficient regularity for practical applications.
\end{remark}
\begin{example}
[An Abstract Counterexample to Lipschitz Continuity in Symmetric-Difference Measure in  Theorem  \ref{thm:lipschitz}]
Let $U=[0,1]\times[0,1]\subset\mathbb{R}^2$. For $t\in[0,1]$, define $x_t=(t,0)$ and
\[
E(t)=[0,\sqrt{t}]\times[0,1]\subset U.
\]
For $0\le s<t\le 1$, we have $E(s)\subset E(t)$, and hence
\[
m(E(t)\triangle E(s))=\sqrt{t}-\sqrt{s}.
\]
Since $\|x_t-x_s\|=t-s$, it follows that
\[
\frac{m(E(t)\triangle E(s))}
{\|x_t-x_s\|}
=\frac{1}{\sqrt{t}+\sqrt{s}}.
\]
In particular, setting $s=0$ gives
\[
\frac{m(E(t)\triangle E(0))}
{\|x_t-x_0\|}
=\frac{1}{\sqrt{t}}\longrightarrow+\infty
\qquad\text{as }t\to0^+.
\]
Consequently, no finite constant $M$ can satisfy
\[
m(E(t)\triangle E(s))\le M\|x_t-x_s\|
\]
for all $s,t$ in any neighborhood of $0$. Thus, Lipschitz continuity of a set-valued map with respect to the symmetric-difference measure does not hold in general without additional assumptions.

This is an abstract counterexample for a set-valued map. It does not, by itself, establish that the sets $E(t)$ arise as visibility regions generated by a fixed obstacle.
\end{example}

We now present oscillation estimate and Poincar\'e-Wirtinger inequality for the descriptor.

\begin{theorem}[Oscillation Estimate for the Descriptor]
\label{thm:oscillation}
Let \(W : \Omega \setminus \mathcal{O} \to \mathbb{R}^N\) be Lipschitz on a bounded, connected subset \(\Omega' \subset \Omega \setminus \mathcal{O}\) with $m(\Omega') \neq 0$ and Lipschitz constant \(L_{\Omega'} < \infty\). Then, for every \(1 \le p \le \infty\),
\begin{equation}
\| W - \bar{W} \|_{L^p(\Omega')} \le \operatorname{diam}(\Omega') \, (m(\Omega'))^{1/p} \, L_{\Omega'}, 
\end{equation}
where
\[
\bar{W} := \frac{1}{m(\Omega')} \int_{\Omega'} W(y) \, dy.
\]
For \(p = \infty\), the estimate reads:
\[
\| W - \bar{W} \|_{L^\infty(\Omega')} \le \operatorname{diam}(\Omega') \, L_{\Omega'}.
\]
\end{theorem}

\begin{proof}
Let \(L := L_{\Omega'}\). Since \(W\) is Lipschitz on \(\Omega'\), for every \(x, y \in \Omega'\), we have:
\begin{equation}
\| W(x) - W(y) \| \le L \| x - y \|. 
\end{equation}

Taking the average over \(y \in \Omega'\), we get:
\begin{equation}
\begin{aligned}
\| W(x) - \bar{W} \|
&= \left\| W(x) - \frac{1}{m(\Omega')} \int_{\Omega'} W(y) \, dy \right\| \\
&= \left\| \frac{1}{m(\Omega')} \int_{\Omega'} (W(x) - W(y)) \, dy \right\| \\
&\le \frac{1}{m(\Omega')} \int_{\Omega'} \| W(x) - W(y) \| \, dy \\
&\le \frac{L}{m(\Omega')} \int_{\Omega'} \| x - y \| \, dy.
\end{aligned} 
\end{equation}

Since \(\Omega'\) is bounded, its diameter \(D := \operatorname{diam}(\Omega') = \sup_{x,y \in \Omega'} \| x - y \| < \infty\). Thus:
\begin{equation}
\| W(x) - \bar{W} \| \le L D, \quad \forall x \in \Omega'. 
\end{equation}

Taking the \(L^p\)-norm on both sides:
\begin{equation}
\| W - \bar{W} \|_{L^p(\Omega')} \le D \, m(\Omega')^{1/p} \, L. 
\end{equation}

This completes the proof.
\end{proof}

\begin{theorem}[Poincar\'e-Wirtinger Inequality for the Descriptor]
\label{thm:poincare}
Suppose the assumptions of Theorem  \ref{thm:lipschitz} hold. Let $\Omega' \subset \Omega \setminus \mathcal{O}$ be a bounded, connected Lipschitz domain with $m(\Omega') \neq 0$.
Then, for every \(1 \le p < \infty\), there exists a constant \(C(\Omega', p) > 0\) depending only on \(\Omega'\) and \(p\) such that
\begin{equation}
\| W - \bar{W} \|_{L^p(\Omega')} \le C(\Omega', p) \| \nabla W \|_{L^p(\Omega')}, 
\end{equation}
where
\[
\bar{W} := \frac{1}{m(\Omega')} \int_{\Omega'} W(x) \, dx.
\]
\end{theorem}

\begin{proof}
By Theorem \ref{thm:lipschitz}, $W$ is Lipschitz on the $\Omega'$, we have \(W \in W^{1,\infty}(\Omega';\mathbb{R}^N)\). Since \(\Omega'\) is bounded, this implies \(W \in W^{1,p}(\Omega';\mathbb{R}^N)\) for every \(1 \le p < \infty\).

Because \(\Omega'\) is a bounded Lipschitz domain, the classical Poincar\'e-Wirtinger inequality (see ~\cite{Bebendorf2003}) applies to functions in \(W^{1,p}(\Omega')\). Therefore, there exists a constant \(C(\Omega', p) > 0\), depending only on the domain and \(p\), such that:
\[
\| W - \bar{W} \|_{L^p(\Omega')} \le C(\Omega', p) \| \nabla W \|_{L^p(\Omega')}.
\]
This completes the proof.
\end{proof}

\begin{remark}
\begin{enumerate}
    \item In the foundational work by An et al.~\cite{an2026}, the authors only need the Lipschitz property of \(W\) to guarantee that the descriptor changes stably when the UAV position changes. The Poincar\'e inequality is a stronger result, but it is not necessary for the main purpose of that paper.
    \item If \(\Omega'\) has a smoother boundary or satisfies a cone condition, the constant \(C\) can be improved and may become independent of \(\Omega'\) (the sharp Poincar\'e-Wirtinger inequality).
    \item For \(p = 2\), this is the classical Poincar\'e inequality commonly used in finite element methods and the theory of elliptic partial differential equations.
\end{enumerate}
\end{remark}

\section*{A Computational Framework for the Descriptor Components}
\label{sec:computational_framework}

In this section, we establish a rigorous computational framework for evaluating
the descriptor components defined in (3). Since the integrand involves the
indicator function of the visibility region $V(x^*)$, which depends on the
parameter $x^*$ and has a complex, non-smooth boundary, a direct analytical
integration is not feasible. We overcome this difficulty by transforming the
integral into polar coordinates centered at $x^*$ and applying Fubini's theorem
in the Lebesgue sense. The following lemma justifies the change of variables
and the use of iterated integrals.

\subsection*{Preliminary Lemma: Polar Coordinate Transformation for Lebesgue Integrals}

\begin{lemma}
\label{lem:fubini_polar}
Let $\Omega \subset \mathbb{R}^2$ be bounded, and let
$F : \mathbb{R}^2 \to \mathbb{R}$ be a Lebesgue measurable function such that

\[
\int_{\mathbb{R}^2} |F(x)| \, dm(x) < \infty,
\]

where $m$ denotes the Lebesgue measure on $\mathbb{R}^2$. Then, under the polar
coordinate transformation $T : [0,\infty) \times [0,2\pi] \to \mathbb{R}^2$
defined by $T(r,\theta) = (r\cos\theta, r\sin\theta)$, we have

\begin{equation}
\label{eq:polar_change}
\int_{\mathbb{R}^2} F(x) \, dm(x) =
\int_{0}^{2\pi} \int_{0}^{\infty} F(r\cos\theta, r\sin\theta) \, r \, dr \, d\theta,
\end{equation}

where the right-hand side is understood as a Lebesgue integral on the rectangle
$[0,\infty) \times [0,2\pi]$ with respect to the product measure
$dm(r) \otimes dm(\theta)$.

\end{lemma}

\begin{proof}
The transformation $T$ is a $C^1$-diffeomorphism from
$(0,\infty) \times (0,2\pi)$ onto $\mathbb{R}^2 \setminus \{(0,0)\}$, up to
a set of Lebesgue measure zero (namely, the ray $\theta = 0$ and the origin).
The Jacobian determinant of $T$ is given by

\[
|\det J_T(r,\theta)| =
\left| \det \begin{pmatrix}
\cos\theta & -r\sin\theta \\
\sin\theta & r\cos\theta
\end{pmatrix} \right| = r.
\]

Since $F \in L^1(\mathbb{R}^2)$, the function
$G(r,\theta) := F(r\cos\theta, r\sin\theta) \, r$ is measurable, being the
composition of measurable functions, and satisfies

\[
\int_{0}^{2\pi} \int_{0}^{\infty} |G(r,\theta)| \, dr \, d\theta =
\int_{\mathbb{R}^2} |F(x)| \, dm(x) < \infty,
\]

by the standard change-of-variables theorem for Lebesgue integrals. This theorem
is a consequence of the Radon--Nikodym theorem and the Jacobian formula, and
it holds for any measurable, integrable function under a $C^1$-diffeomorphism.

Thus, $G \in L^1([0,\infty) \times [0,2\pi])$. By Fubini's theorem for
Lebesgue integrals on product spaces, for nonnegative measurable functions,
the iterated integral equals the product integral:

\[
\int_{[0,\infty) \times [0,2\pi]} G \, d(m \otimes m) =
\int_{0}^{2\pi} \left( \int_{0}^{\infty} G(r,\theta) \, dr \right) d\theta.
\]

Therefore, the identity \eqref{eq:polar_change} holds.
\end{proof}

\begin{remark}
\label{rem:fubini_application}
Lemma \ref{lem:fubini_polar} applies directly to our setting by choosing

\[
F(x) = f(x - x^*) \chi_{V(x^*) \cap U_i(x^*) \cap \Omega}(x).
\]

Since $\Omega$ is bounded and $f \in L^{1}(\Omega-\Omega)$, we have
$F \in L^1(\mathbb{R}^2)$ because

\[
\int_{\mathbb{R}^2} |F(x)| \, dm(x) \le
\int_{\Omega} |f(x - x^*)| \, dm(x) < \infty.
\]

The characteristic function $\chi_{V(x^*) \cap U_i(x^*)}$ is measurable, as
$V(x^*)$ is either open or has polygonal boundary (hence measurable), and
the intersection of measurable sets is measurable. Therefore, the hypotheses
of Lemma \ref{lem:fubini_polar} are satisfied. We emphasize that Fubini's
theorem does not require the domain of integration to be a Cartesian product;
it only requires the integrand to be measurable and absolutely integrable.
The polar coordinate transformation converts the original domain into a
region described by simple radial bounds, making the iterated integral
computable.
\end{remark}

\begin{remark}
\label{rem:riemann_vs_lebesgue}
A common misconception is that Fubini's theorem only applies to rectangular
domains because of its elementary formulation in calculus courses. In fact,
the classical Fubini--Tonelli theorem states that for any $\sigma$-finite
measure spaces $(X,\mathcal{A},\mu)$ and $(Y,\mathcal{B},\nu)$, and any
measurable $h : X \times Y \to [0,\infty]$,

\[
\int_{X \times Y} h \, d(\mu \otimes \nu) =
\int_X \left( \int_Y h(x,y) \, d\nu(y) \right) d\mu(x),
\]

with the corresponding statement for real-valued integrable functions.
The change of variables simply replaces the measure space
$(\mathbb{R}^2, \mathcal{B}(\mathbb{R}^2), m)$ with
$([0,\infty) \times [0,2\pi], \mathcal{B}([0,\infty)) \otimes \mathcal{B}([0,2\pi]), m \otimes m)$
with density $r$. This is a standard operation in measure theory and does
not restrict the domain to rectangles.
\end{remark}

\subsection*{Main Computational Proposition}

We now state the main result that allows practical computation of the
descriptor components.

\begin{proposition}
\label{prop:polar_formula}
Let $\Omega \subset \mathbb{R}^2$ be a bounded domain, $\mathcal{O} \subset \Omega$
be the obstacle set, and $x^* \in \Omega \setminus \mathcal{O}$. Assume that a neighborhood $B(x^*, R)$ (with $R > 0$) is partitioned into $N_r$ concentric rings and $N_\theta$ angular sectors, where $N_r, N_\theta \in \mathbb{N}^*$. The total number of partitions is $N = N_r N_\theta$. Let $R_k = kR/N_r$ for $k = 0, \dots, N_r$, and $\theta_j = 2\pi j/N_\theta$ for $j = 0, \dots, N_\theta$.

For each $i \in \{1, \dots, N\}$, define the ring index $k = \lceil i/N_\theta \rceil$ and the sector index $j = ((i-1) \bmod N_\theta) + 1$. The partition cell $U_i(x^*)$ centered at $x^*$ is defined as:
$$ U_i(x^*) = \{ x^* + (r \cos\theta, r \sin\theta) : R_{k-1} \le r \le R_k, \theta \in [\theta_{j-1}, \theta_j] \}. $$

Define the visibility radius function $\rho_{x^*} : [0,2\pi] \to (0,\infty]$ by

\begin{equation*}
\label{eq:visibility_radius}
\rho_{x^*}(\theta) := \inf \left\{ r > 0 : x^* + (r\cos\theta, r\sin\theta) \in
\partial \mathcal{O} \right\},
\end{equation*}

with the convention that $\rho_{x^*}(\theta) = \infty$ if the ray never intersects the boundary of $\mathcal{O}$. Suppose $f \in L^{1}(\Omega-\Omega)$
and that $\rho_{x^*}$ is measurable. Then the descriptor component
$w_i(x^*)$ defined in (\ref{eq: descriptor-components}) can be expressed as

\begin{equation}
\label{eq:polar_formula}
w_i(x^*) = \int_{\theta_{i-1}}^{\theta_i}
\int_{R_{k-1}}^{\widehat{R}}
f(r\cos\theta, r\sin\theta) \, \chi_{\Omega}\big( x^* + (r\cos\theta, r\sin\theta) \big) \, r \, dr \, d\theta,
\end{equation}
where $\widehat{R} = \max\{R_{k-1}, \, \min\{R_k, \rho_{x^*}(\theta)\}\}$.
\end{proposition}

\begin{proof}
For fixed $x^*$, consider the change of variables
$x = x^* + (r\cos\theta, r\sin\theta)$, which maps the rectangle
$(r,\theta) \in [0,\infty) \times [0,2\pi]$ onto $\mathbb{R}^2$.
By Lemma \ref{lem:fubini_polar}, the Lebesgue integral over $\mathbb{R}^2$
is transformed into the iterated integral in polar coordinates, provided the
integrand is absolutely integrable. The latter condition is guaranteed by
Remark \ref{rem:fubini_application}.

Now, a point $x = x^* + (r\cos\theta, r\sin\theta)$ belongs to the visibility
region $V(x^*)$ if and only if the entire line segment from $x^*$ to $x$ does
not intersect $\mathcal{O}$. In polar coordinates, this condition is equivalent
to $t \le \rho_{x^*}(\theta)$ for all $0 \le t \le r$, i.e.,
$r \le \rho_{x^*}(\theta)$. Indeed, if $r > \rho_{x^*}(\theta)$, then the ray
in direction $\theta$ meets
the boundary of 
obstacle before reaching $r$, so the point is not visible from $x^*$.
Conversely, if $r \le \rho_{x^*}(\theta)$, then the entire segment 
avoids all obstacles by definition of $\rho_{x^*}$.

Thus, up to sets of Lebesgue measure zero, we have the pointwise identity in polar coordinates for the region $V(x^*) \cap U_i(x^*) \cap \Omega$:
$$ R_{k-1} \le r \le \max\{R_{k-1}, \min\{R_k, \rho_{x^*}(\theta)\}\}, \quad \theta \in [\theta_{j-1}, \theta_j], \quad \text{and } x \in \Omega. $$

The boundaries of $V(x^*)$ and
$U_i(x^*)$ have measure zero when $\Omega$ and $\mathcal{O}$ have polygonal
or sufficiently regular boundaries, so these exceptional sets do not affect
the integral.

Substituting this into $w_i(x^*)$
and applying Lemma \ref{lem:fubini_polar}, with $\widehat{R} = \max\{R_{k-1}, \min\{R_k, \rho_{x^*}(\theta)\}\}$
we obtain

\[
\begin{aligned}
w_i(x^*) &= \int_{\mathbb{R}^2} f(x - x^*) \chi_{V(x^*) \cap U_i(x^*) \cap \Omega}(x) \, dm(x) \\
&= \int_{0}^{2\pi} \int_{0}^{\infty} f(r\cos\theta, r\sin\theta)
\chi_{[\theta_{i-1},  \theta_i\}]}(\theta)\chi_{\big[ R_{k-1}, \widehat{R} \big]}(r) \, \chi_{\Omega}\big( x^* + (r\cos\theta, r\sin\theta) \big)\, r \, dr \, d\theta \\
&= \int_{\theta_{i-1}}^{\theta_i}
\int_{R_{k-1}}^{\widehat{R}}
f(r\cos\theta, r\sin\theta) \, \chi_{\Omega}\big( x^* + (r\cos\theta, r\sin\theta) \big) \, r \, dr \, d\theta.
\end{aligned}
\]
This completes the proof. 
\end{proof}

\subsection*{Concrete Computational Examples}

We now illustrate the use of formula (\ref{prop:polar_formula}) with explicit
numerical examples.

\begin{example}
\label{ex:polar_computation_constant}
Let $\Omega = [-2,2] \times [-2,2] \subset \mathbb{R}^2$ be a square domain with
no obstacles ($\mathcal{O} = \emptyset$). Take $x^* = (0,0)$ and choose
$f \equiv 1$. Consider a single polar sector $U_1$ corresponding to the
first quadrant:
\[
U_1 = \left\{ (r,\theta) : 0 \le r \le 1, \; 0 \le \theta \le \frac{\pi}{2} \right\}.
\]
We compute $w_1(0,0)$ using formula \eqref{eq:polar_formula}.

First, we determine the visibility radius $\rho(\theta)$ for $\theta \in [0, \pi/2]$.
Since there are no obstacles, the ray in direction $\theta$ never intersects $\partial\mathcal{O}$, we have $\rho(\theta) = \infty$ for all $\theta \in [0, \pi/2]$.

Thus
$\max\{R_0, \min\{R_1, \rho(\theta)\}\} = \max\{0, \min\{1, \infty\}\} = 1$ for all $\theta \in [0, \pi/2]$ and $\chi_\Omega(r \cos\theta, r \sin\theta) = 1$ for all $r \in [0,1]$, $\theta \in [0, \pi/2]$.

Applying \eqref{eq:polar_formula} with $f \equiv 1$, we get
\[
\begin{aligned}
w_1(0,0) &= \int_{0}^{\pi/2} \int_{0}^{1} 1 \cdot 1 \cdot r \, dr \, d\theta
= \frac{\pi}{4}.
\end{aligned}
\]
Thus, $w_1(0,0) = \pi/4$, which is exactly the area of the quarter-circle of
radius $1$ in the first quadrant. This result is consistent with the geometric
interpretation of the descriptor: it measures the weighted visible area in
each sector.
\end{example}

\begin{example}
\label{ex:polar_computation_nonconstant}
To demonstrate the formula with a non-constant weight function $f$, consider
the same domain $\Omega = [-2,2]^2$, $x^* = (0,0)$, no obstacles, and choose
$f(x,y) = e^{-(x^2 + y^2)}$. In polar coordinates,
$f(r\cos\theta, r\sin\theta) = e^{-r^2}$. For the same sector $U_1$
($0 \le r \le 1$, $0 \le \theta \le \pi/2$), we have
\[
\begin{aligned}
w_1(0,0) &= \int_{0}^{\pi/2} \int_{0}^{1} e^{-r^2} \cdot 1 \cdot r \, dr \, d\theta
= \frac{\pi}{4} (1 - e^{-1}).
\end{aligned}
\]
This shows that the Gaussian weight function penalizes points farther from $x^*$,
and the integral is computed with the same polar-coordinate reduction.
The numerical value is approximately $0.7854 \times 0.6321 \approx 0.4963$.
\end{example}

\begin{example}
\label{ex:polar_computation_obstacle}
We now consider a scenario with a simple obstacle to illustrate how
$\rho_{x^*}(\theta)$ changes. Let $\Omega = [-2,2]^2$ and let
$\mathcal{O} = [0.5, 1.5] \times [-1.5, 0.5]$ be a rectangular obstacle.
Take $x^* = (0,0)$ and $f \equiv 1$. Consider the sector
$U_1$ with $0 \le \theta \le \pi/2$ and $R_1 = 1$.

For $\theta \in [0, \pi/2]$, we determine the visibility radius $\rho(\theta)$, which is the distance to the first intersection with the boundary of the obstacle $\partial\mathcal{O}$.
\begin{itemize}
	\item For $0 \le \theta \le \dfrac{\pi}{4}$, the ray intersects $\partial\mathcal{O}$ at $x = 0.5$. Thus, the intersection distance is $r = \dfrac{0.5}{\cos\theta}$. Since this distance is bounded by $\dfrac{0.5}{\cos(\pi/4)} = \dfrac{\sqrt{2}}{2} < R_1 = 1$, we have $\max\{R_0, \min\{R_1, \rho(\theta)\}\} = \max\left\{0, \dfrac{1}{2\cos\theta}\right\} = \dfrac{1}{2\cos\theta}$.
	\item For $\dfrac{\pi}{4} < \theta \le \dfrac{\pi}{2}$, the ray never intersects $\partial\mathcal{O}$. Thus
    $$ \max\{R_0, \min\{R_1, \rho(\theta)\}\} = \max\{0, \min\{1, \infty\}\} = 1. $$
\end{itemize}

Since $R_1 = 1$, any point $(r, \theta)$ in the integration domain satisfies $x = r\cos\theta \le 1$ and $y = r\sin\theta \le 1$, meaning it is strictly contained within the domain $\Omega = [-2, 2]^2$. Therefore, the indicator function $\chi_\Omega\big(x^* + (r\cos\theta, r\sin\theta)\big) = 1$ throughout the sector.

Applying formula (20), the integral becomes
\begin{align*}
	w_1(0,0) &= \int_0^{\pi/2} \int_0^{\max\{R_0, \, \min\{R_1, \rho(\theta)\}\}} 1 \cdot 1 \cdot r \, dr \, d\theta \\
	&= \int_0^{\pi/4} \int_0^{\tfrac{1}{2\cos\theta}} r \, dr \, d\theta + \int_{\pi/4}^{\pi/2} \int_0^1 r \, dr \, d\theta \\
	&= \dfrac{1}{8} + \frac{\pi}{8}.
\end{align*}

This example demonstrates how  formula (\ref{prop:polar_formula}) handles obstacles by incorporating
their geometry into the radial upper limit of integration.
\end{example}

\subsection*{Numerical Implementation Remarks}

\begin{remark}
\label{rem:numerical_implementation}
In practice, the inner integral with respect to $r$ can be computed
analytically if an antiderivative of $f(r\cos\theta, r\sin\theta) r$
is known, or numerically using quadrature rules (e.g., Gaussian quadrature)
when $f$ is arbitrary. The outer integral with respect to $\theta$ is
typically discretized according to the angular partition
$\{\theta_i\}_{i=0}^N$.

For each angular interval $[\theta_{i-1}, \theta_i]$, one can sample
$\theta_k$ values and compute $\rho_{x^*}(\theta_k)$ via ray casting
algorithms. For polygonal obstacles, $\rho_{x^*}(\theta)$ is piecewise
of the form $a / \cos(\theta - \theta_0)$ or $a / \sin(\theta - \theta_0)$,
which allows for exact integration of the inner integral when $f$ is
constant or polynomial. For general $f$, adaptive quadrature can be used.

The stability guaranteed by Theorem 3.1 ensures that the descriptor is
not sensitive to small perturbations in the numerical integration, making
the proposed computational framework suitable for real-time UAV
localization applications.
\end{remark}

\begin{remark}
\label{rem:measurability_of_rho}
The measurability of $\rho_{x^*}(\theta)$ is automatic when 
$\mathcal{O}$ have polygonal boundaries. In that case, $\rho_{x^*}$ is
piecewise continuous, hence measurable. For more general domains, if
$\partial \mathcal{O}$ are Lipschitz or rectifiable,
the infimum defining $\rho_{x^*}$ is measurable as well, by standard
results on measurable selections.
\end{remark}

\section{Sampling Refinement  of Lebesgue integrals}
\label{Sampling Refinement}
In practice, each component
$w_i(x^*)$ is computed numerically by evaluating visibility and the weight
function on a fine grid (pixels, sectors, etc.) and summing weighted areas.
We now show that this numerical procedure is \emph{consistent}: as the grid
is refined, the discrete descriptor converges to the exact one, with a
linear rate under a mild extra regularity assumption on $\partial V(x^*)$.

\begin{definition}[Discrete descriptor]
\label{def:discrete-descriptor}
Fix $x^* \in \Omega \setminus \mathcal{O}$  and $i \in \{1,\dots,N\}$, 
for $h>0$, let
\[
\mathcal{P}_i^h = \{ C_{i,1}^h, \dots, C_{i,K_i(h)}^h \}
\]
be a partition of $U_i(x^*)$ into pairwise disjoint, connected, Lebesgue
measurable cells such that
\[
U_i(x^*) = \bigcup_{k=1}^{K_i(h)} C_{i,k}^h \quad (\text{up to a null set}),
\qquad
\mathrm{mesh}(\mathcal{P}_i^h) := \max_{1\le k \le K_i(h)} \mathrm{diam}(C_{i,k}^h) \le h.
\]
For each nonempty cell, choose — in an arbitrary manner, not required to
be measurable or consistent across $h$ — a \emph{sample point}
\[
y_{i,k}^h \in \overline{C_{i,k}^h} \cap \Omega
\]
(e.g.\ its centroid or, in the imaging setting, a pixel center). Define
\[
w_i^h(x^*) := \sum_{k=1}^{K_i(h)} f_{x^*}(y_{i,k}^h)\,
\chi_{V(x^*)}(y_{i,k}^h)\, m(C_{i,k}^h),
\qquad
W^h(x^*) := \big(w_1^h(x^*), \dots, w_N^h(x^*)\big)^{\!\top}.
\]
\end{definition}

Note that $w_i^h(x^*) = \int_{U_i(x^*)\cap \Omega} \varphi_i^h \, dm$, where
$\varphi_i^h$ is the step function equal to
$f_{x^*}(y_{i,k}^h)\chi_{V(x^*)}(y_{i,k}^h)$ on $C_{i,k}^h \cap \Omega$ — i.e.\
$W^h(x^*)$ is exactly the quadrature rule used in Example~\ref{Application4UAV-Ex1}  to compute
$W(x^*)$ from pixelated satellite imagery.

\begin{definition}[Upper Minkowski content]\label{def:minkowski-content}
Let $A \subset \mathbb{R}^d$ be a bounded set, and for $r > 0$ let
\[
  \mathcal{N}_r(A) := \{x \in \mathbb{R}^d : \operatorname{dist}(x, A) \le r\}
\]
denote the closed $r$-neighborhood of $A$. The \emph{upper $(d-1)$-dimensional
Minkowski content} of $A$ is defined as
\[
  \mathcal{M}^{*(d-1)}(A) \;:=\; \limsup_{r \to 0^+} \frac{m(\mathcal{N}_r(A))}{2r},
\]
where $m$ denotes Lebesgue measure in $\mathbb{R}^d$. We say that $A$ has
\emph{finite Minkowski content} if $\mathcal{M}^{*(d-1)}(A) < \infty$, i.e.\
if there exists a constant $M = M(A) < \infty$ and $r_0 > 0$ such that
\[
  m\big(\mathcal{N}_r(A)\big) \;\le\; 2Mr \qquad \text{for all } 0 < r < r_0.
\]
\end{definition}

\begin{remark}
Definition~\ref{def:minkowski-content} is the natural analogue, in the
$r$-neighborhood sense, of the classical notion of Minkowski content
(see, e.g., Federer~\cite{Federer1969} , p. 273) applied to the  $(d-1)$-dimensional
boundary set $A = \partial V(x^*) \subset \mathbb{R}^d$. If $A$ is a finite
union of $C^1$ hypersurfaces (in particular, a finite union of line
segments when $d=2$, as in Examples~\ref{ex:polar_computation_constant}--\ref{ex:polar_computation_obstacle}), then the ordinary limit
\[
  \mathcal{M}^{d-1}(A) := \lim_{r \to 0^+} \frac{m(\mathcal{N}_r(A))}{2r}
\]
exists and equals the $(d-1)$-dimensional Hausdorff measure
$\mathcal{H}^{d-1}(A)$ (e.g.\ the total perimeter length when $d=2$); in
particular the upper content coincides with this limit and is
automatically finite. Only the upper content
$\mathcal{M}^{*(d-1)}$, and the corresponding finiteness bound, is used in
condition (H5) below and in the proof of Theorem \ref{thm:consistency}, since we only
require a one-sided (upper) control on $m(\mathcal{N}_r(\partial V(x^*)))$.
\end{remark}

\begin{theorem}[Consistency of the discrete descriptor]
\label{thm:consistency}
Let $x^* \in \Omega \setminus \mathcal{O}$  be fixed, and let $\{\mathcal{P}_i^h\}_{h>0}$,
$i=1,\dots,N$, be families of partitions as in
Definition~\ref{def:discrete-descriptor}. Assume:
\begin{enumerate}
\item[(H1)] $f$ is Lipschitz on $\Omega-\Omega$ with constant $\mathrm{Lip}(f)$, and
\item[(H2)] $\partial V(x^*)$ has \emph{finite Minkowski content} in the sense of Definition \ref{def:minkowski-content},  i.e., there exists $\mathcal{M} := \mathcal{M}(\partial V(x^*)) < \infty$ such that
\[
m\big(\mathcal{N}_r(\partial V(x^*))\big) \le 2\mathcal{M}\, r
\quad \text{for all sufficiently small } r>0,
\]
where $\mathcal{N}_r(A) := \{x \in \mathbb{R}^d : \operatorname{dist}(x,A) \le r\}$,
\end{enumerate}
then there is a constant $C = C\big(\mathrm{Lip}(f),\, \|f\|_{L^\infty(\Omega-\Omega)},\, m(U),\, \mathcal{M}\big)$
(here $U$
is the fixed neighborhood of the origin introduced in Section \ref{ShapeDescriptor}, so that $m(U) = m(U(x^*))$ by translation invariance of Lebesgue measure)
such that
\[
\|W^h(x^*) - W(x^*)\|_1 \le C\,h
\]
for all sufficiently small $h>0$.
\end{theorem}

\begin{proof}
Since $\Omega$ is bounded, $\overline{\Omega}$ is compact; hence $f_{x^*}$ is continuous on $\overline{\Omega}$ and
$M_f := \max_{x \in \overline{\Omega}} |f_{x^*}(x)| < \infty$.

Fix $i$ and a cell $C_{i,k}^h \in \mathcal{P}_i^h$. Two cases:

\textbf{(a) $C_{i,k}^h \cap \partial V(x^*) = \emptyset$.} As in Step~1,
since $C_{i,k}^h$ is connected and disjoint from $\partial V(x^*)$, it lies
entirely in $V(x^*)$ or entirely in $\Omega\setminus\overline{V(x^*)}$; in
either case $\chi_{V(x^*)}$ is constant ($\equiv \varepsilon_k \in \{0,1\}$)
on $C_{i,k}^h$, and in particular
$\chi_{V(x^*)}(y_{i,k}^h) = \varepsilon_k = \chi_{V(x^*)}(x)$ for all
$x \in C_{i,k}^h$. Using $|x - y_{i,k}^h| \le h$ and (H1)
(so $\mathrm{Lip}(f_{x^*}) = \mathrm{Lip}(f)$, translation-invariant),
\[
\big| f_{x^*}(x)\chi_{V(x^*)}(x) - f_{x^*}(y_{i,k}^h)\chi_{V(x^*)}(y_{i,k}^h)\big|
= \varepsilon_k\,|f_{x^*}(x)-f_{x^*}(y_{i,k}^h)|
\le \mathrm{Lip}(f)\, h ,
\]
for every $x \in C_{i,k}^h$, hence
\[
\int_{C_{i,k}^h} \big|f_{x^*}\chi_{V(x^*)} - \varphi_i^h\big|\,dm
\le \mathrm{Lip}(f)\, h\, m(C_{i,k}^h).
\]

\textbf{(b) $C_{i,k}^h \cap \partial V(x^*) \neq \emptyset$.} Since
$\mathrm{diam}(C_{i,k}^h) \le h$, every point of $C_{i,k}^h$ is within
distance $h$ of $\partial V(x^*)$, so $C_{i,k}^h \subset \mathcal{N}_h(\partial V(x^*))$.
Bounding the integrand crudely by $2M_f$,
\[
\int_{C_{i,k}^h} \big|f_{x^*}\chi_{V(x^*)} - \varphi_i^h\big|\,dm
\le 2M_f\, m(C_{i,k}^h).
\]

Summing over all cells of $\mathcal{P}_i^h$ and using that \lq\lq bad\rq\rq \, cells
(case (b)) are all contained in $\mathcal{N}_h(\partial V(x^*))$ while \lq\lq good\rq\rq \, cells
(case (a)) partition (part of) $U_i(x^*)$,
\[
|w_i(x^*) - w_i^h(x^*)|
\le \mathrm{Lip}(f)\, h\, m(U_i(x^*)) + 2M_f\, m\big(\mathcal{N}_h(\partial V(x^*)) \cap U_i(x^*)\big).
\]
Summing over $i=1,\dots,N$ and using that $\{U_i(x^*)\}$ partitions $U(x^*)$
(so $\sum_i m(U_i(x^*)) = m(U)$ and
$\sum_i m(N_h(\partial V(x^*))\cap U_i(x^*)) = m(N_h(\partial V(x^*)))$), and
then applying (H2),
\[
\begin{aligned}
    \|W^h(x^*)-W(x^*)\|_1 &\le \mathrm{Lip}(f)\, m(U)\, h + 2M_f\, m\big(\mathcal{N}_h(\partial V(x^*))\big) \\
    &\le \Big(\mathrm{Lip}(f)\, m(U) + 4M_f\mathcal{M}\Big) h
    =: C\, h,
\end{aligned}
\]
for all $h$ small enough that (H2) applies. This proves the claim.
\end{proof}

\section{Applications for UAV Localization in GPS-Denied Environments}
\label{Application4UAV}

We now apply the theoretical results to the problem of UAV localization in GPS-denied environments with obstacles, extending the work of Ouyang et al.~\cite{OUYANG20241}, who considered the problem without obstacles.

\subsection{Problem Formulation}

Consider a UAV flying at a fixed altitude \( h > 0 \) over a planar environment \( \Omega \subset \mathbb{R}^2 \). Let \( p \in \mathbb{R}^3 \) denote the UAV's position in 3D space. The UAV is equipped with a downward-facing sensor (e.g., LiDAR, radar, or depth camera) that provides a local observation of the surrounding environment on the ground plane. The environment contains obstacles \( \mathcal{O} \subset \Omega \) that block the line of sight from the ground projection of the UAV.

Define \( \bar x \in \Omega \setminus \mathcal{O} \) as the orthogonal projection of the UAV's position \( p \) onto the plane \( \Omega \):
\[
{\bar x} := \operatorname{proj}_\Omega(p).
\]
Since the UAV flies at a fixed altitude \( h \), the mapping \( p \mapsto \bar x \) is a bijection between the UAV's possible positions (at altitude \( h \)) and points in \( \Omega \).
We then can detect a polygon, say $P$,
that is nearest to $\bar x$.  Therefore, determining the UAV's position \( p \) \textbf{is equivalent to determining \( P \)}.

As established in An et al.~\cite{an2026}, we consider a vertex $x^*$ of $P$.
The visible region \( V(x^*) \) from \( x^* \) is defined as in (2): it consists of all points \( x \in \Omega \) such that the line segment from \( x^* \) to \( x \) does not intersect any obstacle \( \mathcal{O} \). This models the ground-level visibility from the UAV's ground projection. We partition the neighborhood \( U \) of \( x^* \) into \( N \) cells \( \{U_i\}_{i=1}^N \) (e.g., polar sectors). The descriptor \( W(x^*) \in \mathbb{R}^N \) is computed as in formula (\ref{prop:polar_formula}), with components \( w_i(x^*) \) representing the weighted visible area in each cell as seen from the ground projection \( x^* \).

\subsection{Map Matching and Localization}\label{subsec:map-matching}

In the localization pipeline, a reference map of descriptors is precomputed. Given a  descriptor \(W(x^*) \),  the localization problem reduces to finding \( \bar x \in \Omega \) that minimizes:
\[
\| W(\bar x) - W(x^*) \|.
\]

\begin{figure}[htbp]
\centering
\includegraphics[width=\textwidth]{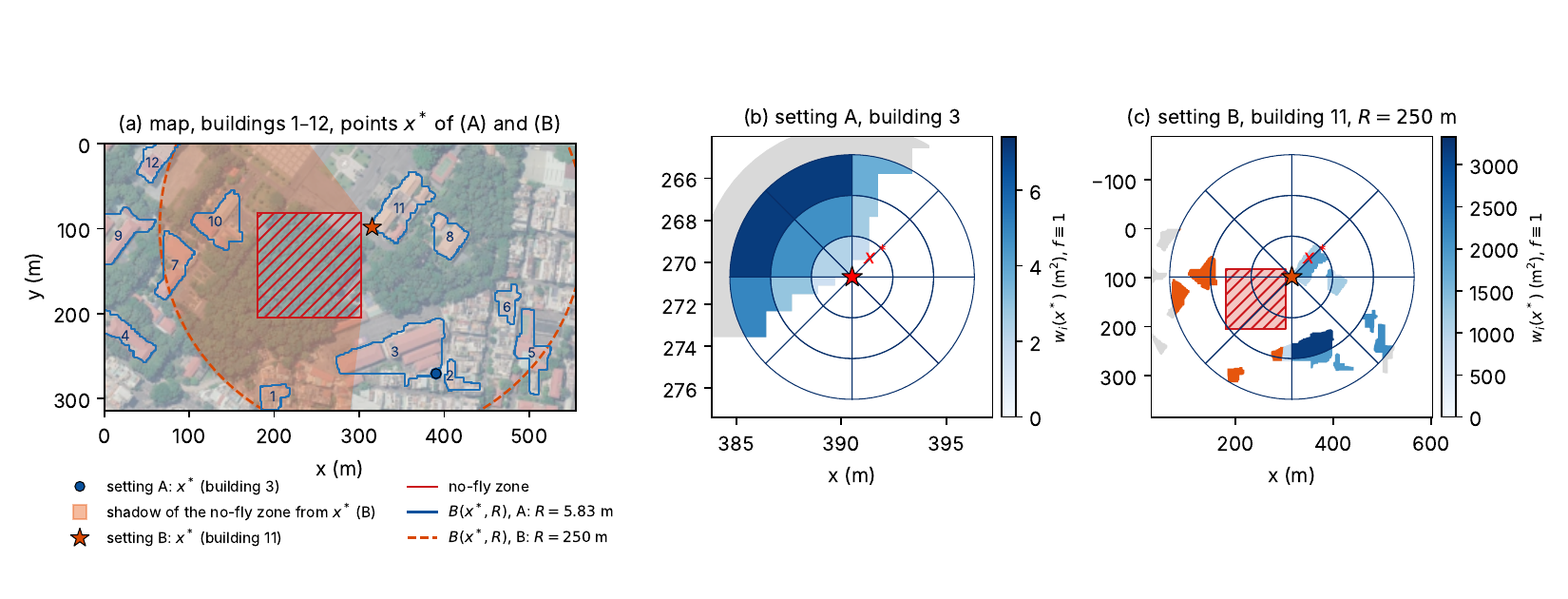}
\caption{Example~\ref{Application4UAV-Ex1}. (a) The map with the twelve building polygons (blue) and the no-fly zone (hatched). Dot: the point $x^*$ of setting~(A), the south-east corner of building~3, with the disk $B(x^*,R)$, $R=5.83$\,m. Star: the point $x^*$ of setting~(B) on building~11, with the disk $B(x^*,R)$, $R=250$\,m, and the shadow of the no-fly zone seen from $x^*$ (orange). (b) Setting~(A) at the corner of building~3: $\Omega_b$ (light gray), the cells $U_i(x^*)$ for $(n,k)=(3,3)$, and the sets $E_i(x^*)=V(x^*)\cap U_i(x^*)$ colored by $w_i(x^*)$. (c) Setting~(B): the no-fly zone (hatched) and the parts of the buildings that it hides (red) are not in $V(x^*)$.}
\label{fig:ex51-setup}
\end{figure}

 Theorem \ref{thm:oscillation} provides an oscillation estimate that bounds the variation of \( W \) over any connected subregion \( \Omega' \):
\[
\| W - \bar{W} \|_{L^p(\Omega')} \le \operatorname{diam}(\Omega') |\Omega'|^{1/p} L_{\Omega'}.
\]
This estimate can be used to design adaptive grid refinement strategies: in regions where the descriptor varies slowly (small \( L_{\Omega'} \)), a coarser grid suffices; in regions with rapid variation, the grid must be finer to achieve accurate localization.
\begin{example}\label{Application4UAV-Ex1}
On a real map we compute the quantities in Theorems~\ref{thm:lipschitz}, \ref{thm:oscillation} and~\ref{thm:poincare} for the weight $f\equiv1$, use them in map matching (Section~\ref{subsec:map-matching}), and show how an obstacle changes $W$ through the visible set~\eqref{eq: visibility-set}. The constants $M_{x^*}$ and $L_{\Omega'}$ below are estimated from the same samples as the left-hand sides of~(5) and~(13). The comparisons in~(i) and~(ii) therefore show how sharp these bounds are, not whether they hold.

\emph{Map and settings.} The map is that of Examples~4.2--4.3 in~\cite{an2026}: an aerial image near Gia Dinh Park, Ho Chi Minh City, at $2.445$ pixels per meter ($555\times 314$\,m). Twelve buildings, numbered $1$ to $12$, are represented by the connected orthogonal convex hulls (COCH) of their roof contours, and a closed square no-fly zone of side $122.7$\,m plays the role of the obstacle. Lengths are in meters, in the coordinates of the image ($x$ to the east, $y$ to the south). Let $\Omega_b$ be the union of the twelve closed building polygons, $\mathcal{O}$ the no-fly zone, and $\Omega=\Omega_b\cup\mathcal{O}$. By~\eqref{eq: visibility-set}, a point $x\in\Omega$ is visible from $x^*$ when the segment $[x^*,x]$ does not meet $\mathcal{O}$; the segment may cross the ground outside $\Omega$. Up to a null set, $V(x^*)\subset\Omega_b$, so the components~\eqref{eq: descriptor-components} measure building area only. Since $\Omega$ is not connected, Proposition~\ref{prop:polar_formula}, which is stated for a domain, does not apply directly; we evaluate~\eqref{eq: visibility-set} directly by polygon clipping instead.
\begin{itemize}
\item[(A)] The setting of~\cite{an2026}, $R=5.83$\,m, at one vertex: the south-east corner of building~3, $x^*=(390.5,270.7)$. In~\cite{an2026} the descriptor is computed at four vertices of every building; one vertex is enough to illustrate the theorems. The point is $110.1$\,m from $\mathcal{O}$, so the disk $B(x^*,R)$ does not meet $\mathcal{O}$ and $V(x^*)\cap U(x^*)=\Omega_b\cap U(x^*)$.
\item[(B)] The vertex of building~11 closest to $\mathcal{O}$, $x^*=(315.3,98.5)$, at distance $12.7$\,m, with $R=250$\,m. The disk now contains buildings behind the no-fly zone, which are not in $V(x^*)$. The radius is chosen so that the hidden part of $\Omega_b\cap B(x^*,R)$ has positive measure.
\end{itemize}

\emph{Weight.} As in~\cite{an2026}, $f\equiv1$ on $\mathbb{R}^2$, so $w_i(x^*)=m(E_i(x^*))$. A constant function is Lipschitz with $\mathrm{Lip}(f)=0$; also $\|f\|_{L^\infty}=1$, and $f\in L^1(\Omega-\Omega)$ because $\Omega-\Omega$ is compact. Hypothesis~(i) of Theorem~\ref{thm:lipschitz} holds and the term $\mathrm{Lip}(f)\,m(\Omega)$ in~(5) vanishes: if~(ii) holds with constant $M_{x^*}$, then
\[
\|W(y)-W(z)\|\le\sqrt N\,M_{x^*}\|y-z\|
\]
for $y,z$ in the neighbourhood of~(ii). Thus $W$ changes only through the sets $E_i$. A nonconstant weight would add $\sqrt N\,\mathrm{Lip}(f)\,m(\Omega)$ to this constant, whatever $R$ is.

\emph{Computation of $W$.} The partition of $B(0,R)$ has $n$ rings of equal width and $2^k$ equal sectors, $(n,k)=(3,3)$ or $(5,5)$, i.e.\ $N=24$ or $160$. We obtain $V(x^*)\cap B(x^*,R)$ by removing from $\Omega\cap B(x^*,R)$ the set $\mathcal{O}$ and the shadow of each edge of $\mathcal{O}$ seen from $x^*$; intersecting with the cells gives polygons $E_i(x^*)$, and $w_i(x^*)$ is their area. 
This computation reproduces $w_1=\pi/4$ in Example~\ref{ex:polar_computation_constant} and $w_1=1/8+\pi/8$ in Example~\ref{ex:polar_computation_obstacle} to within $10^{-5}$. Figure~\ref{fig:ex51-setup} shows both settings; in each, $12$ of the $24$ components are nonzero, and $\|W(x^*)\|_1$ is $40.4\,\mathrm{m}^2$ in~(A) and $12{,}122\,\mathrm{m}^2$ in~(B).

\emph{(i) Theorem~\ref{thm:lipschitz}.} We take $z=x^*$ and $y=x^*+\delta u$, with $\delta=0.01$, $0.02$, $0.05$, $0.1$, $0.2$, $0.5$\,m and $16$ equally spaced unit vectors $u$, and keep $y\in\Omega\setminus\mathcal{O}$. These are points of the building of $x^*$, so the neighbourhood in~(4) is one-sided; $5$ directions remain at each point. Let
\[
L_{\mathrm{emp}}=\max_{y}\frac{\|W(y)-W(x^*)\|_2}{\|y-x^*\|},
\qquad
M_{x^*}=\max_{i,y}\frac{m\big(E_i(y)\triangle E_i(x^*)\big)}{\|y-x^*\|}.
\]
Since $|w_i(y)-w_i(x^*)|\le m(E_i(y)\triangle E_i(x^*))$, we have $L_{\mathrm{emp}}\le L:=\sqrt N M_{x^*}$ for these samples. Table~\ref{tab:ex51} gives the values. For $(3,3)$, $M_{x^*}$ is $8.9$\,m in~(A) and $114.6$\,m in~(B), and $L_{\mathrm{emp}}/L$ is $0.11$ and $0.26$; the bound is loose because $\sqrt N$ assumes that all components change by the maximal amount. Finitely many samples cannot verify hypothesis~(ii), which concerns all pairs $y,z$ near $x^*$.

\emph{(ii) Theorems~\ref{thm:oscillation} and~\ref{thm:poincare}.} At both points the building has a right angle at $x^*$, so $\Omega'=B(x^*,0.5)\cap\Omega$ is a quarter disk of diameter $0.71$\,m: bounded, connected, convex, with Lipschitz boundary, and contained in $\Omega\setminus\mathcal{O}$. We evaluate $W$ for $(3,3)$ on a grid of step $0.05$\,m in $\Omega'$ ($90$ points); $\bar W$ is the grid mean.

For~(13) with $p=\infty$, let $L_{\Omega'}$ be the largest quotient $\|W(y)-W(z)\|/\|y-z\|$ over grid points. The two sides are $1.26$ and $3.22\,\mathrm{m}^2$ in~(A), and $52.9$ and $106.8\,\mathrm{m}^2$ in~(B), ratios $0.39$ and $0.50$. On the grid the inequality holds identically, since $\|W(x)-\bar W\|\le\max_y\|W(x)-W(y)\|\le\operatorname{diam}(\Omega')L_{\Omega'}$.

Theorem~\ref{thm:poincare} gives no value of $C(\Omega',p)$. For convex $\Omega'\subset\mathbb{R}^2$ and $p=2$, $C(\Omega',2)=\operatorname{diam}(\Omega')/\pi$ by Payne and Weinberger~\cite{PayneWeinberger1960} (see also~\cite{Bebendorf2003}), applied to each component of $W$; here $C(\Omega',2)=0.225$\,m, so~(18) holds at both points. The grid quotient $C_{\mathrm{emp}}=\|W-\bar W\|_{L^2(\Omega')}/\|\nabla W\|_{L^2(\Omega')}$, with central differences, is $0.124$\,m in~(A) and $0.146$\,m in~(B), i.e.\ $0.55$ and $0.65$ times $C(\Omega',2)$. With steps $0.025$ and $0.0125$\,m these ratios become $0.53$, $0.52$ and $0.63$, $0.62$.

\emph{(iii) Map matching.} In~\cite{an2026} two descriptors match when their $\ell^1$ distance is below $\varepsilon=5.35\,\mathrm{m}^2$ ($32\,\mathrm{px}^2$). Since $|w_i(y)-w_i(z)|\le m(E_i(y)\triangle E_i(z))$, summing~(4) over $i$ gives
\[
\|W(y)-W(z)\|_1\le N M_{x^*}\|y-z\|,
\]
so a vertex located with error below $\varepsilon/(NM_{x^*})$ keeps its descriptor within $\varepsilon$ of the reference. With the estimates of~(i), this error is $0.025$\,m for $(3,3)$ and $0.011$\,m for $(5,5)$ in~(A), and $0.0019$\,m and $0.0004$\,m in~(B). With the sampled $\ell^1$ quotient $L^{(1)}_{\mathrm{emp}}$ in place of $NM_{x^*}$ one obtains $0.47$\,m in~(A) for both partitions and $0.014$\,m, $0.012$\,m in~(B); these are estimates, not bounds. A reference grid of descriptors must therefore be about $114.6/8.9\approx13$ times finer near the point of~(B). Small $\ell^1$ distance does not by itself identify the vertex; this part concerns stability only.

\emph{(iv) Occlusion, setting~(B).} Table~\ref{tab:ex51-radius} shows the hidden area as $R$ grows. Nothing is hidden up to $R=140$\,m; at $R=250$\,m, $30\%$ of the building area in the disk is hidden: buildings~1, 7, 10, 12 entirely and $541$ of the $5{,}615\,\mathrm{m}^2$ of building~3. Compared with the same point without the obstacle ($\mathcal{O}=\emptyset$), $6$ of the $24$ components of $W(x^*)$ for $(3,3)$ change, four of them to $0$, and $\|W(x^*)\|_1$ drops from $17{,}376$ to $12{,}122\,\mathrm{m}^2$. The other $18$ components are unchanged, as~\eqref{eq: descriptor-components} predicts: only cells containing hidden points change.
\end{example}

\begin{table}[ht!]
\centering
\caption{Example~\ref{Application4UAV-Ex1}. Lipschitz constants for $f\equiv1$ at the point of each setting; $L_{\mathrm{emp}}$ and $L=\sqrt N M_{x^*}$ (the right-hand side of~(5)) in m$^2$ per $m$ of displacement. The last column is dimensionless.}
\label{tab:ex51}
\begin{tabular}{llrrr}
\hline
setting & $(n,k)$ & $L_{\mathrm{emp}}$ & $L$ & $L_{\mathrm{emp}}/L$ \\
\hline
A & $(3,3)$ & 4.59 & 43.7 & 0.11 \\
A & $(5,5)$ & 2.76 & 39.1 & 0.07 \\
B & $(3,3)$ & 145.9 & 561.5 & 0.26 \\
B & $(5,5)$ & 93.4 & 1168.1 & 0.08 \\
\hline
\end{tabular}
\end{table}

\begin{table}[ht!]
\centering
\caption{Example~\ref{Application4UAV-Ex1}, setting~(B). Area of buildings in the disk, $m(\Omega_b\cap B(x^*,R))$, and the part of it hidden by the no-fly zone, for several radii $R$ (areas in m$^2$).}
\label{tab:ex51-radius}
\small
\begin{tabular}{rrrrll}
\hline
$R$ (m) & $m(\Omega_b\cap B(x^*,R))$ & hidden & hidden (\%) & hidden entirely & hidden in part \\
\hline
100 & 4{,}025 & 0 & 0.0 & -- & -- \\
150 & 6{,}410 & 44 & 0.7 & -- & 3 \\
180 & 11{,}342 & 1{,}964 & 17.3 & 10 & 3 \\
215 & 13{,}811 & 2{,}918 & 21.1 & 1, 7, 10 & 3 \\
250 & 17{,}376 & 5{,}254 & 30.2 & 1, 7, 10, 12 & 3 \\
\hline
\end{tabular}
\end{table}

\backmatter

\bmhead{Acknowledgements}
The authors gratefully acknowledge the research program entitled ``UAV Self-Localization and Navigation without GPS'' of Vietnam National University Ho Chi Minh City. The authors acknowledge Ho Chi Minh City University of Technology (HCMUT), VNU-HCM and IVS Joint Stock Company for supporting this study.

\section*{Declarations}

\bmhead{Funding}
This research did not receive any specific grant from funding agencies in the public, commercial, or not-for-profit sectors.

\bmhead{Competing interests}
The authors declare that they have no conflict of interest.

\bmhead{Ethics approval and consent to participate}
Not applicable.

\bmhead{Consent for publication}
Not applicable.

\bmhead{Data and code availability}
The code and data of Example~\ref{Application4UAV-Ex1} (reference map, no-fly zone, computation and analysis scripts, and the results in Tables~\ref{tab:ex51} and~\ref{tab:ex51-radius}) are available at \url{https://github.com/dungta84/Feature_3_Lebesgue_descriptor_Lipschitz_Poincare}.

\bmhead{Author contribution}
\textcolor{red}{[DRAFT --- to be confirmed by all authors; the same information is entered in the submission system.]} Conceptualization: Phan Thanh An, Pham Thanh Huu; formal analysis: Pham Thanh Huu, Phan Thanh An, Quan Van On; software, data curation, validation and visualization (Example~\ref{Application4UAV-Ex1}): Anh-D\~ung Tran; writing---original draft: Pham Thanh Huu, Anh-D\~ung Tran; writing---review and editing: all authors; supervision: Phan Thanh An. All authors read and approved the final manuscript.

\bmhead{Use of AI tools}
During the preparation of this work the authors used Claude (Anthropic) to edit the English text, to check the proofs and the numerical statements with the Lean~4 proof assistant and its Mathlib library, and to check the reference list. After using this tool, the authors reviewed and edited the content as needed and take full responsibility for the content of the published article.

\bibliography{references}

\end{document}